\documentclass[11pt,leqno]{amsart}
\usepackage{amscd}
\usepackage{color}
\usepackage[symbol]{footmisc}
\usepackage{amssymb}
\usepackage{amsfonts}
\usepackage{latexsym}
\usepackage{verbatim}
\usepackage{bbm}
\usepackage[shortlabels]{enumitem}
\usepackage[backref=page]{hyperref}
\renewcommand*{\backref}[1]{}
\renewcommand*{\backrefalt}[4]{%
	\ifcase #1 (Not cited).%
	\or        (Cited on page~#2).%
	\else      (Cited on pages~#2).%
	\fi}
\hypersetup{colorlinks=true,linkcolor=blue,citecolor=blue,urlcolor=black}

\newcommand{\R}{\mathbb{R}}
\newcommand{\C}{\mathbb{C}}
\newcommand{\PSH}{\mathrm{PSH}}

\newcommand{\g}{\mathfrak{g}}

\renewcommand{\epsilon}{\varepsilon}
\renewcommand{\phi}{\varphi}

\theoremstyle{plain}
\newtheorem{thm}{Theorem}[section]
\newtheorem{prop}[thm]{Proposition}
\newtheorem{lem}[thm]{Lemma}
\newtheorem{cor}[thm]{Corollary}

\theoremstyle{definition}
\newtheorem{defn}[thm]{Definition}

\title{On the existence of special Hermitian metrics on lcK manifolds}

\begin{document}


\address{Giovanni Gentili\\ Aarhus University\\ Institut for Matematik\\
8000, Aarhus C\\ Denmark.}
\email{giovanni.gentili@math.au.dk}

\address{Alexandra Otiman\\ Aarhus University\\ Institut for Matematik\\
8000, Aarhus C\\ Denmark \\ and
Institute of Mathematics “Simion Stoilow” of the Romanian Academy 21 Calea Grivitei Street, 010702, Bucharest, Romania}
\email{aiotiman@math.au.dk}

\medskip

\author{Giovanni Gentili and Alexandra Otiman}

\begin{abstract}
    We prove that a compact locally conformally K\" ahler (lcK) manifold cannot admit strongly Gauduchon metrics, unless it is K\" ahler, in particular it cannot admit balanced metrics. Moreover, we give more evidence towards the incompatibility between locally conformally K\" ahler metrics and SKT metrics in complex dimension $\geq 3$, by proving that Kato manifolds and lcK with potential manifolds cannot admit SKT metrics. 
\end{abstract}

\maketitle

\section{Introduction}

Locally conformally K\"ahler and balanced metrics are two natural generalizations of K\"ahler metrics on complex manifolds. A Hermitian form $\omega$ on a complex manifold $X$ is called \emph{locally conformally K\"ahler} (\emph{lcK}) if every point on the manifold admits an open neighbourhood on which $\omega$ is conformal to a K\"ahler metric. Equivalently,
\[
d\omega=\theta\wedge\omega\,,\qquad d\theta=0\,,
\]
where $\theta$ is its Lee form. The lcK structure is called \emph{strict} when $\omega$ is not globally conformal to a K\"ahler metric, i.e. when $\theta$ is not exact. The \emph{balanced} condition, whose study was pioneered by Michelsohn \cite{Mic82}, requires instead $\omega$ to satisfy $d\omega^{n-1}=0$, where $n=\dim_{\mathbb C}X$. Although it is easy to see that a metric satisfying both conditions is necessarily K\"ahler, the existence of two different such metrics on the same compact complex non-K\"ahler manifold is a more subtle question.

A cohomological approach to this problem was proposed in \cite[Conjecture 4.14]{OV25} and further developed in \cite{OV25b}. For a closed real one-form $\theta$, the form $d^c\theta=-d(J\theta)$ is a real, $d$-exact $(1,1)$-form whose Bott--Chern class depends only on $[\theta]\in H^1_{\mathrm{dR}}(X,\mathbb R)$. Ornea--Verbitsky conjectured that, for the Lee form of a strict lcK metric, $0\neq [d^c\theta]_{\mathrm{BC}}\in H^{1,1}_{\mathrm{BC}}(X,\R)$ is pseudoeffective, i.e. $d^c\theta$ is Bott--Chern cohomologous to a positive current. They also show that such a conjecture implies the non-existence of a balanced metric $\omega_{\mathrm{B}}$ on a compact strict lcK manifold $(X^n,\omega,\theta)$. Indeed, the balanced condition $d\omega^{n-1}_{\mathrm{B}}=0$ and the exactness of $d^c\theta$ imply that the integral of $d^c \theta \wedge \omega^{n-1}_{\mathrm{B}}$ has to vanish by Stokes' theorem, contradicting the pseudoeffectivity of $[d^c\theta]_{\mathrm{BC}}$. Our main result proves this positivity conjecture and establishes the lcK--balanced incompatibility in full generality.

\begin{thm}\label{thm:main}
Let $(X^n,\omega,\theta)$ be a compact strictly lcK manifold of complex dimension $n\geq2$. Then, for every Gauduchon metric $\omega_{\mathrm{G}}$ on $X$,
\[\int_X d^c\theta\wedge\omega_{\mathrm{G}}^{n-1}>0.\]
Consequently, $[d^c\theta]_{BC}$ is a nonzero pseudoeffective Bott--Chern class and $X$ admits no strongly Gauduchon metrics, in particular no balanced metrics.
\end{thm}

Recall that a Hermitian metric $\omega_{\mathrm{G}}$ is called \emph{Gauduchon} if $dd^c\omega_{\mathrm{G}}^{n-1}=0$ and \emph{strongly Gauduchon} if $\partial{\omega}_{\mathrm{G}}^{n-1}$ is $\overline{\partial}$-exact. On a compact complex manifold, every conformal class of Hermitian metrics contains a Gauduchon representative \cite{Gau77b}. However, not every manifold admits a strongly Gauduchon metric, and the obstruction lies in the existence of a non-zero positive, $(1, 1)$-current that is $d$-exact \cite[Prop. 4.3]{Pop13}. Theorem \ref{thm:main} gives precisely such a current. 

\medskip

The lcK--balanced incompatibility has previously been established for compact nilmanifolds with left-invariant complex structures \cite{OOS23}, completely solvable almost abelian solvmanifolds \cite{Par21b}, Vaisman manifolds \cite{AO23}, and hyperbolic suspensions \cite{FGV25}. Related nonexistence results for balanced metrics hold on Oeljeklaus--Toma and Kato manifolds \cite{Oti22,IOPR22}. We refer to \cite{OS25} for a survey.

More broadly, the compatibility of special Hermitian structures has been investigated in several settings, including the related problem of coexistence of balanced and SKT metrics (i.e. such that $dd^c \omega=0$), known as the Fino--Vezzoni conjecture \cite{FV15}. Such a conjecture has sparked a considerable amount of research \cite{CZ26a,CZ26b,CRS22,DP23,FGV19,FV16,FV26,FS25,FG26b,GP23,Kwo26a,Kwo26b}. Further speculations of incompatibilities of different kinds of Hermitian metrics led to a more general version of the conjecture, stating that a compact complex manifold admitting metrics in two of the three classes comprising lcK, balanced and SKT metrics must admit a K\"ahler metric \cite{FGV25,OV25} (see also \cite[Questions 47.88--47.90]{OV24}). The statement concerning lcK and SKT metrics requires $\dim_\C \geq 3$ as there are compact non-K\"ahler surfaces carrying both types of metrics.

We also make progress on the incompatibility of strict lcK and SKT metrics in $\dim_\C \geq 3$ by proving the result in three settings: compact quotients of Lie groups by a lattice when the lcK structure is left-invariant, Kato manifolds and lcK with potential manifolds, which essentially cover all the known classes of examples of lcK manifolds.

\medskip

The proof of Theorem \ref{thm:main} combines the viscosity theory of Harvey--Lawson \cite{HL11} with pluripotential methods. The key step is to show that $d^c\theta$ is semipositive at some point for every compact lcK manifold, using an auxiliary smallest-eigenvalue equation and an integral estimate specific to lcK geometry. Conformal changes then yield positivity against Gauduchon metrics, while pseudoeffectivity follows from Lamari's criterion \cite{Lam99}.

\section{Overview of the proof}

In the Vaisman case, the crucial step in proving the incompatibility with balanced metrics was the remark that $d^c\theta$ is a semi-positive $(1, 1)$-form. This no longer holds for a non-Vaisman lcK metric and there is no reason to believe that on a compact lcK manifold, there exists an lcK metric with semipositive $d^c\theta$. What we shall focus on instead is proving that for any lcK metric there exists a point $p$ such that $d^c\theta_p \geq 0$. To this aim, we shall study the smallest eigenvalue of $d^c\theta$ with respect to $\omega$. Let us first recall some basic facts.

For a real $(1,1)$-form $\eta$ and a point $p \in X$, let $A_\eta:T_pX\to T_pX$ be the unique endomorphism defined by $g(A_\eta X,Y)=\eta(X,JY)$. It is self-adjoint and commutes with $J$, therefore $A_\eta$ will have $n$ real eigenvalues $\lambda_{1,\omega}(\eta)(p)\leq\cdots\leq\lambda_{n,\omega}(\eta)(p)$, each of them corresponding to a 2-dimensional real eigenspace that is $J$-invariant. Equivalently, in a suitable complex coframe at $p$,
\begin{equation*}
  \omega_p=i\sum_{j=1}^n\zeta^j\wedge\overline{\zeta^j},
  \qquad
  \eta_p=i\sum_{j=1}^n\lambda_{j,\omega}(\eta)(p)
                  \zeta^j\wedge\overline{\zeta^j}.
\end{equation*}
Thus, $\eta\geq0$ means that all these eigenvalues are
non-negative, in particular the smallest eigenvalue, $\lambda_{\min,\omega}(\eta): = \lambda_{1,\omega}(\eta) \geq 0$. Note that in general $\lambda_{\min,\omega}(\eta)$ is just a continuous function, which might not be smooth on $X$. We start by proving the following lemma:

\begin{lem}\label{smallest eigenneg}
Let $(X^n,\omega,\theta)$ be a compact lcK manifold. The function $\lambda_{\min,\omega}(d^c\theta)$
cannot be a negative constant.
\end{lem}

\begin{proof}
Suppose $\lambda_{\min,\omega}(d^c\theta)\equiv-c$ with $c>0$. Then $d^c\theta+c\omega\geq0$ and has a zero
eigenvalue at every point. Consequently, $(d^c\theta+c\omega)^n=0$. However, we shall prove that for every constant $c>0$ such that $d^c\theta +c\omega\geq 0$, we have
\begin{equation}\label{volume}
    \int_X (d^c\theta+c\omega)^n \geq c^n \int_X \omega^n,
\end{equation}
which will then automatically contradict the assumption $\lambda_{\min,\omega}(d^c\theta)\equiv-c$, since the volume $\int_X \omega^n>0$. In order to prove \eqref{volume}, write, for simplicity, $A:=d^c\theta +c\omega \geq 0 $. We have $d A=c\theta \wedge \omega$. Hence, by integration by parts, for $1\leq r \leq n-1$, we obtain
\[
\int_X d^c\theta \wedge A^r\wedge \omega^{n-r-1}=rc\int_X \theta \wedge J\theta \wedge A^{r-1} \wedge \omega^{n-r}+(n-r-1)\int_X \theta \wedge J\theta \wedge A^r \wedge \omega^{n-r-1} \geq 0\,.
\]
Here, when $r=0$ we simply have $\int_X d^c\theta \wedge \omega^{n-1}=(n-1)\int_X \theta \wedge J\theta \wedge \omega^{n-1} \geq 0$. Consequently, in all cases we deduce
\[
\int_X A^{r+1} \wedge \omega^{n-r-1}=\int_X (d^c \theta +c\omega) \wedge A^r \wedge \omega^{n-r-1}\geq c\int_X A^r\wedge \omega^{n-r}\,.
\]
Since this holds for all $0\leq r\leq n-1$, by iterating we obtain $\int_X A^n \geq c^n \int_X \omega^n$, as desired.
\end{proof}

Let us fix now an lcK metric $\omega$ and assume there is no positivity point for $d^c\theta$. This translates into $\lambda_{\min,\omega}(d^c\theta)<0$. A natural question to pose would be whether one can change conformally the metric to $\omega_v:=e^{-v}\omega$ in such a way that its corresponding Lee form $\theta_v:=\theta-dv$ satisfies
\begin{equation}\label{eqv}
\lambda_{\min,\omega_v}(d^c\theta_v)\equiv -c,
\end{equation}
where $c$ is a positive constant. Since rescaling the reference metric by $e^{-v}$ multiplies the eigenvalues by $e^v$, the above relation is equivalent to the existence of a smooth solution $v$ to 
\begin{equation}\label{eqvisc}
      \lambda_{\min,\omega}\bigl(d^c\theta+dd^cv\bigr)
  +ce^{-v}=0.
\end{equation}
On the one hand, a smooth solution cannot exist by Lemma \ref{smallest eigenneg}. On the other hand, this motivates the analytical study of the solutions of \eqref{eqvisc}. By adding a constant to $v$, we can assume $c=1$ and in a sense we shall make precise in the sequel we prove that whenever $\lambda_{\min,\omega}(d^c\theta)<0$ there is always a \textit{viscosity solution} to \eqref{eqvisc}, which is continuous, but not necessarily $\mathcal{C}^2$, so the equation is interpreted through smooth test functions touching $v$ from above and below.

Finally, we use global approximations of a viscous solution $v$ in order to apply the smooth volume inequality \eqref{volume}. Namely, we take smooth functions $v_j \rightarrow v$ and constants $c_j > 1$ such that $c_j \rightarrow 1$ and 
\begin{equation*}
    d^c\theta+dd^cv_j+c_je^{-v_j}\omega \geq 0.
\end{equation*}
Then $e^{-v_j}\omega$ is an lcK metric and \eqref{volume} gives $\int_X(d^c\theta+dd^cv_j+c_je^{-v_j}\omega)^n \geq c_j^n\int_Xe^{-nv_j}\omega^n$, which cannot happen since the left hand side tends to $(d^c\theta+dd^cv+e^{-v}\omega)^n=0$ and the right hand side tends to the positive number $\int_Xe^{-nv}\omega^n$. Here, as we shall see, pluripotential theory enables us to make sense of $(d^c\theta+dd^cv+e^{-v}\omega)^n$ even though the function $v$ is merely continuous.

\section{Preliminaries}

\subsection{Viscosity solutions}

We recall some basic notions from the theory of viscosity solutions, following \cite{CIL92}, and the formulation in terms of subequations developed by Harvey and Lawson \cite{HL11}.
\smallskip

Let $M$ be a smooth manifold of real dimension $m$, and denote by $J^2(M)$ its second jet bundle. In local coordinates, the second jet of a $\mathcal{C}^2$ function $u$ at $x\in M$ is represented by $j_x^2u=(u(x),Du(x),D^2u(x))$. Consider a continuous second-order operator $F\colon J^2(M)\to\mathbb R$ and the equation $F(j_x^2u)=0$. We assume that $F$ is degenerate elliptic, meaning that, in local coordinates,
\[
F(x,r,p,A+P)\leq F(x,r,p,A),\qquad P\geq 0,
\]
where $P\geq 0$ means that $P$ is positive semidefinite.

The notion of viscosity solution allows us to interpret this equation for functions which are not necessarily twice differentiable. The key idea is to replace the derivatives of the unknown function by those of smooth functions touching it from above or below. Here a function $\varphi$ touches another function $u$ from above at a point $x_0$ if $\varphi(x_0)=u(x_0)$ and $\varphi\geq u$ in a neighbourhood of $x_0$. Touching from below is defined by reversing the inequality.

\begin{defn}[{\cite[Section 2]{CIL92}}]
Let $u\colon M\to\mathbb R$.
\begin{enumerate}
    \item The function $u$ is a \emph{viscosity subsolution} of $F=0$ if it is upper semicontinuous and, whenever a $\mathcal{C}^2$ function $\varphi$ touches $u$ from above at $x_0\in M$, one has $F(j_{x_0}^2\varphi)\leq 0$.
    \item The function $u$ is a \emph{viscosity supersolution} of $F=0$ if it is lower semicontinuous and, whenever a $\mathcal{C}^2$ function $\varphi$ touches $u$ from below at $x_0\in M$, one has $F(j_{x_0}^2\varphi)\geq 0$.
    \item The function $u$ is a \emph{viscosity solution} if it is both a viscosity subsolution and a viscosity supersolution.
\end{enumerate}

\end{defn}

Harvey and Lawson \cite{HL11} developed a geometric formulation of viscosity solutions in which differential inequalities are described by subsets of the jet bundle, called \emph{subequations}. This approach is particularly useful for establishing comparison principles on manifolds.

\begin{defn}[{\cite[Definition 3.9]{HL11}}]\label{def:subeq}
A subset $\mathcal F\subseteq J^2(M)$ is called a \emph{subequation} if it satisfies the following conditions:
\begin{enumerate}
    \item \emph{Positivity:} if $(r,p,A)\in\mathcal F_x$ and $P\geq 0$, then $(r,p,A+P)\in\mathcal F_x$.
    \item \emph{Negativity:} if $(r,p,A)\in\mathcal F_x$ and $s\leq 0$, then $(r+s,p,A)\in\mathcal F_x$.
    \item \emph{Topology:} $\mathcal F=\overline{\operatorname{Int}\mathcal F},$ $ \mathcal F_x=\overline{\operatorname{Int}\mathcal F_x},$ $ \operatorname{Int}\mathcal F_x=(\operatorname{Int}\mathcal F)_x.$
\end{enumerate}
Here $\mathcal F_x=\mathcal F\cap J_x^2(M)$, and the interior and closure of $\mathcal F_x$ are taken in the fibre $J_x^2(M)$.
\end{defn}

The positivity condition expresses degenerate ellipticity, while negativity describes monotonicity with respect to the value of the unknown function. The topological condition ensures that the subequation is determined by its interior, both globally and fibrewise.
\smallskip

Following \cite[Definition 2.2]{HL11}, an upper semicontinuous function $u$ on an open set $U\subseteq M$ is called \emph{$\mathcal F$-subharmonic} if, for every $x\in U$ and every $\mathcal{C}^2$ function $\varphi$ touching $u$ from above at $x$, one has $j_x^2\varphi\in\mathcal F_x$. We denote the set of such functions by $\mathcal F(U)$.

The \emph{dual subequation} of $\mathcal F$ is defined by
\[
\widetilde{\mathcal F}:=-(J^2(M)\setminus\operatorname{Int}\mathcal F).
\]
A continuous function $u$ is called \emph{$\mathcal F$-harmonic} if $u\in\mathcal F(M)$ and $-u\in\widetilde{\mathcal F}(M)$; see \cite[Definitions 3.1 and 3.6]{HL11}.

To relate this formulation to the preceding definition, suppose that $\mathcal F=\{F\leq 0\}$ is a subequation and that $\operatorname{Int}\mathcal F=\{F<0\}$. Then $\mathcal F$-subharmonic functions are precisely the viscosity subsolutions of $F=0$, while $-u\in\widetilde{\mathcal F}(M)$ is equivalent to $u$ being a viscosity supersolution. Thus $\mathcal F$-harmonic functions are exactly the viscosity solutions of $F=0$.

We next recall two properties that guarantee the comparison principle. The first concerns the local structure of a subequation.

\begin{defn}[{\cite[Definitions 6.11--6.13]{HL11}}]
A subequation $\mathcal F\subseteq J^2(M)$ is \emph{locally affinely jet-equivalent to a constant-coefficient subequation} if every point of $M$ admits a coordinate neighbourhood $U$ and a smooth affine jet bundle automorphism $\Phi\colon J^2(U)\to J^2(U)$ such that
\[
\Phi(\mathcal F|_U)=U\times\mathcal F_0,
\]
where $\mathcal F_0\subseteq\mathbb R\times\mathbb R^m\times\operatorname{Sym}^2(\mathbb R^m)$ is a constant-coefficient subequation.

In local jet coordinates, the automorphism has the form
\[
\Phi_x(r,p,A)=\bigl(r+a(x),\,g(x)p+b(x),\,h(x)Ah(x)^t+L_x(p)+B(x)\bigr),
\]
where $g,h\colon U\to\operatorname{GL}(m,\mathbb R)$ are smooth, $L_x\colon\mathbb R^m\to\operatorname{Sym}^2(\mathbb R^m)$ is a smoothly varying linear map, and $(a,b,B)$ is a smooth section of $J^2(U)$.
\end{defn}

In other words, after a suitable smooth affine transformation of the jets, the subequation becomes independent of the base point. Notice that jet-equivalence is a transformation of the jet bundle, not necessarily a change of variables for the unknown function.

The second property concerns approximation by strictly subharmonic functions. Fix a bundle metric on $J^2(M)$. For $c>0$, define
\[
\mathcal F_x^c:=\{J\in\mathcal F_x:\operatorname{dist}(J,J_x^2(M)\setminus\mathcal F_x)\geq c\}.
\]
Thus $\mathcal F_x^c$ consists of jets lying at least a distance $c$ from the complement of $\mathcal F_x$.

\begin{defn}[{\cite[Definitions 7.4 and 9.1]{HL11}}]
An upper semicontinuous function $u$ on an open set $U\subseteq M$ is \emph{strictly $\mathcal F$-subharmonic} if every point $x\in U$ admits a neighbourhood $V\subseteq U$ and a constant $c>0$ such that every upper test jet of $u$ at every point of $V$ belongs to $\mathcal F^c$. We denote this class by $\mathcal F_{\mathrm{strict}}(U)$.

We say that the \emph{strict approximation property} holds for $\mathcal F$ on $M$ if, for every compact set $K\subseteq M$, every $u\in\mathcal F(M)$ and every $\varepsilon>0$, there exists $u_\varepsilon\in\mathcal F_{\mathrm{strict}}(K)$ such that
\[
|u_\varepsilon-u|\leq\varepsilon\qquad\text{on }K.
\]
Here $\mathcal F_{\mathrm{strict}}(K)$ denotes the upper semicontinuous functions on $K$ that are strictly $\mathcal F$-subharmonic on $\operatorname{Int}K$.
\end{defn}

Strict approximation means that every $\mathcal F$-subharmonic function can be uniformly approximated on compact sets by functions satisfying the subequation with a locally uniform positive margin.

We can now formulate the comparison principle. For a compact set $K\subseteq M$, write $\mathcal F(K)$ for the upper semicontinuous functions on $K$ that are $\mathcal F$-subharmonic on $\operatorname{Int}K$.

\begin{defn}[{\cite[Definition 8.1]{HL11}}]
The \emph{comparison principle} holds for a subequation $\mathcal F$ on $M$ if, for every compact set $K\subseteq M$ and every pair $u\in\mathcal F(K)$ and $v\in\widetilde{\mathcal F}(K)$,
\[
u+v\leq 0\text{ on }\partial K\quad\Longrightarrow\quad u+v\leq 0\text{ on }K\,.
\]
\end{defn}

We will use the following result of Harvey and Lawson.

\begin{thm}[{\cite[Theorems 8.3, 9.2 and 10.1]{HL11}}]\label{thm:HL}
Let $\mathcal F\subseteq J^2(M)$ be a subequation which is locally affinely jet-equivalent to a constant-coefficient subequation. If the strict approximation property holds for $\mathcal F$ on $M$, then the comparison principle holds for $\mathcal F$.
\end{thm}

Indeed, local affine jet-equivalence implies weak comparison by \cite[Theorem 10.1]{HL11}, while strict approximation upgrades weak comparison to full comparison by \cite[Theorem 9.2]{HL11}. The passage from local to global weak comparison is established in \cite[Theorem 8.3]{HL11}.

\subsection{Monge--Ampère measures}
In this subsection we define Monge--Amp\`ere products for continuous real $(1,1)$-forms. We begin by recalling the Bedford--Taylor construction \cite{BT82}. 

\medskip

Let $U\subseteq \C^n$ be an open subset we denote by $\PSH(U)$ the set of plurisubharmonic (psh) functions on $U$ that are not identically $-\infty$. Given a function $u\in \PSH(U)\cap L^\infty(U)$, the seminal work of Bedford--Taylor \cite{BT82}, allows to define the closed positive $(j,j)$-currents $(dd^cu)^j$ for $1\leq j\leq n$. For the readers' convenience, we briefly recall here the definition.

If $T$ is a closed positive $(p,p)$ current with measure coefficients then $uT$ is a well-defined $(p,p)$-current for any $u\in \PSH(U) \cap L^\infty_{\mathrm{loc}}(U)$, hence we may set
\[
 dd^cu\wedge T :=dd^c(uT)\,,
\]
where $dd^c$ is taken in the sense of current theory. It can be seen that $dd^cu\wedge T$ is still closed and positive (e.g. \cite[Chapter III, Proposition 3.2]{Dem12}). Therefore it allows for an inductive definition:
\[
T_0:=1\,,\qquad T_j:=(dd^cu)^j:=dd^c(uT_{j-1})\,, \quad 1\leq j\leq n\,.
\]

A function on a compact Hermitian manifold $(X^n,\omega)$ is called \emph{quasi-plurisubharmonic} (quasi-psh) if it is locally given as the sum of a smooth and a plurisubharmonic function. Let $\chi$ be a continuous real $(1,1)$-form on $X$. A quasi-psh function $u\colon X\to \R\cup\{-\infty\}$ such that $\chi+dd^cu\geq 0$ in the weak sense of currents is called $\chi$-psh and we will denote $\PSH(X,\chi)$ the set of all such functions. We refer the reader to \cite{Dem12,Din19,GZ17} for further details on $\chi$-psh functions. When $\chi$ is K\"ahler, the Bedford--Taylor approach can be appropriately adapted to bounded $\chi$-psh functions to define $(\chi+ dd^cu)^j$ inductively via
\[
(\chi+ dd^cu)\wedge T:=\chi \wedge T+dd^c(uT)\,,
\]
see \cite{GZ05} for further details.

However, if $\chi$ is merely Hermitian and not closed, one has to follow an alternative path. The construction was made explicit in \cite{DK12} (see also \cite[Section~1.1.1]{GL22}). The important observation here is that the Hermitian form $\chi$ need be neither smooth nor positive. Let $\chi$ be a continuous real $(1,1)$-form on $X$, and $u\in \PSH(X,\chi)\cap L^\infty(X)$. Fix a relatively compact coordinate chart $U\Subset X$ and choose a smooth strictly psh function $\rho$ on $U$ such that $\beta:= dd^c\rho > \chi$. By definition, $u+\rho\in\PSH(U)$. Bedford--Taylor theory then allows to define the closed positive $(j,j)$-currents
\[
(\beta + dd^cu)^j=(dd^c(\rho+u))^j\,, \qquad 1\leq j\leq n\,,
\]
over $U$. Next, we define the closed $(p,p)$-current $(dd^cu)^p$ by mimicking Newton's binomial expansion:
\begin{equation}\label{eq:ddc}
(dd^cu)^p:= \sum_{j=0}^p\binom pj (\beta + dd^cu)^j \wedge (-\beta)^{p-j}\,, \qquad 1 \leq p \leq n\,.
\end{equation}
Finally, we define
\begin{equation}\label{eq:MAdef}
(\chi+dd^cu)^k := \sum_{p=0}^k \binom kp (dd^cu)^p \wedge \chi^{k-p}\,,\qquad 0\leq k\leq n\,.
\end{equation}
We emphasise that no derivative of $\chi$ appears, hence the definition is well-given even when $\chi$ is merely continuous.
It will be useful to insert \eqref{eq:ddc} into \eqref{eq:MAdef}. Using the identity $\binom kp\binom pj=\binom kj\binom{k-j}{p-j}$ we obtain
\[
\begin{split}
(\chi+dd^cu)^k &= \sum_{p=0}^k\sum_{j=0}^p \binom kp \binom pj (\beta + dd^cu)^j \wedge (-\beta)^{p-j} \wedge \chi^{k-p}\\
&=\sum_{j=0}^k \sum_{p=j}^k\binom kj\binom{k-j}{p-j} (\beta + dd^cu)^j \wedge (-\beta)^{p-j} \wedge \chi^{k-p}\,,
\end{split}
\]
hence, using again the binomial expansion, we get
\begin{equation}\label{eq:expansion}
 (\chi+dd^cu)^k
 =\sum_{j=0}^k\binom kj
 (\beta + dd^cu)^j
 \wedge(\chi-\beta)^{k-j}\,, \qquad 1\leq k\leq n\,.
\end{equation}

The facts that such a definition does not depend on the choice of the function $\rho$, that agrees on two overlapping charts and that yields a positive current can all be seen with a standard convolution argument as follows. Let $u_\epsilon:=u\star \eta_\epsilon $ and $\chi_\epsilon:= \chi \star \eta_\epsilon $ be the convolutions with a radial kernel $\eta_\epsilon$ defined on a slightly smaller relatively compact neighbourhood. Since $\chi_\epsilon + dd^cu_\epsilon = (\chi+dd^cu)\star \eta_\epsilon \geq 0$ its powers remain semipositive. For every smooth $\rho$ as before we have
\[
dd^c(u_\epsilon+\rho)=dd^c((u+\rho)\star \eta_\epsilon)+dd^c(\rho-\rho\star \eta_\epsilon)\,.
\]
Invoking \cite[Chapter~III, Theorem~3.7]{Dem12} we deduce that $(dd^c(u_\epsilon+\rho))^j \to (dd^c(u +\rho))^j$. As \(\chi_\varepsilon\to\chi\) uniformly, the binomial expression \eqref{eq:MAdef} is the weak limit of the positive smooth forms $ (\chi_\epsilon + dd^cu_\epsilon)^k$. In particular this argument proves that $(\chi+dd^cu)^k$ is positive, its definition does not depend on the choice of $\rho$ and is coherent on overlapping charts. Hence, by a covering argument, $(\chi+dd^cu)^k$ is a globally defined positive $(k,k)$-current on $X$.

\section{A viscosity solvability result}
In this section we construct a continuous viscosity solution of an auxiliary smallest-eigenvalue equation. The proof uses the comparison theory and Perron method of Harvey--Lawson \cite{HL11}. 

\begin{lem}\label{lem:viscosity}
Let $(X^n,\omega)$ be a compact Hermitian manifold and $\eta$ a smooth real $(1,1)$-form on $X$ such that $\lambda_{\min,\omega}(\eta)<0$ everywhere. Then there exists a unique continuous viscosity solution $v$ of
\begin{equation}\label{eq:mineigen}
\lambda_{\min,\omega}(\eta+dd^c v)+\mathrm{e}^{-v}=0\,.
\end{equation}
\end{lem}
\begin{proof}
We aim to apply the comparison principle of Harvey--Lawson and then their Perron's method \cite[Theorem 12.4]{HL11} to conclude. All we need to do is check that the assumptions are verified. We first establish comparison by verifying local affine jet equivalence and strict approximation, and then apply Perron's method. For the local equivalence, consider the subset $\mathcal F$ of the second jet bundle $J^2(X)$ defined by
\[
\mathcal{F}_x:=\left\{ j^2_x\phi\in J^2(X)_x \mid \lambda_{\min,\omega_x}(\eta_x+dd^c \phi_x)+\mathrm{e}^{-\phi(x)}\geq 0\right\}\,.
\]
It is not difficult to check that the set $\mathcal{F}$ is a subequation.
Let $U\subseteq X$ be a holomorphic coordinate neighbourhood and denote $J_0$ the standard complex structure in the underlying real coordinates. The symmetric tensor associated to $dd^c \phi$ is then represented by $ D^2\phi+J_0^tD^2\phi J_0 $. Write $G(x)$ and $E(x)$ for the matrices associated with $\omega$ and $\eta$ in these coordinates, respectively. Then, for a coordinate jet $(r,p,A)\in \R \times \R^{2n}\times \mathrm{Sym}^2(\R^{2n})$, at a point $x\in X$ we can rewrite the subequation condition as
\[
\lambda_{\min}\left(G(x)^{-1/2}\left(E(x)+A+J_0^tA J_0 \right)G(x)^{-1/2} \right)+\mathrm{e}^{-r}\geq 0\,.
\]
The transformation
\[
\Phi_x(r,p,A):=\left(r,p,G(x)^{-1/2}(\tfrac{1}{2}E(x)+A)G(x)^{-1/2} \right)
\]
is a smooth affine jet bundle automorphism in the sense of \cite[Section 6]{HL11}. Since $E(x)$ and $G(x)$ commute with $J_0$, we deduce that $\Phi$ maps $\mathcal{F}\vert_U$ onto $U\times \mathcal{F}_0$, where
\[
\mathcal{F}_0:=\left\{ (r,p,A) \mid \lambda_{\min}\left(A+J_0^tAJ_0\right)+ \mathrm{e}^{-r} \geq 0\right\}\,.
\]
The subequation $\mathcal{F}_0$ does not depend on $x\in U$, so $\mathcal{F}$ is locally affinely jet-equivalent to a Euclidean subequation.

Next we show that the strict approximation property holds for $\mathcal{F}$. Let $w$ be a $\mathcal F$-subharmonic function and, for $\epsilon>0$, set $w_\epsilon=w-\epsilon.$ If $\phi$ touches $w_\epsilon$ from above at $x$, then $\phi+\epsilon$ touches $w$ from above at $x$. Consequently,
\[
\lambda_{\min,\omega_x}(\eta_x+dd^c\phi_x)+\mathrm{e}^{-\phi(x)-\epsilon}\geq 0\,.
\]
It follows that
\[
\lambda_{\min,\omega_x}(\eta_x+dd^c\phi_x)+\mathrm{e}^{-\phi(x)}\geq (\mathrm{e}^\epsilon-1)\mathrm{e}^{-\phi(x)-\epsilon}=(\mathrm{e}^\epsilon-1)\mathrm{e}^{-w(x)}\geq(\mathrm{e}^\epsilon-1)\mathrm{e}^{-\sup_Xw}>0\,.
\]
Let $j^2_x\phi$ be the $2$-jet of $\phi$ and let $j^2_x\psi\in J^2(X)_x$ be another jet on the same fibre over $x$ such that $\|j^2_x\phi- j^2_x\psi\|\leq c$. On $X$, the complex Hessian depends linearly on the first and second derivatives of a jet, with uniformly bounded coefficients. Hence there is a constant $C>0$ such that
\[
|\phi(x)-\psi(x)|\leq c\,, \qquad - c\, C \omega_x\leq dd^c\phi_x-dd^c\psi_x\leq c\, C \omega_x\,.
\]
As $\psi(x)\leq \phi(x)+c$ we have $\mathrm{e}^{-\psi(x)}\geq \mathrm{e}^{-\phi(x)-c}$, hence
\[
\lambda_{\min,\omega_x}\left(\eta_x+dd^c\psi_x\right)+\mathrm{e}^{-\psi(x)}\geq \mathrm{e}^{-\phi(x)}(\mathrm{e}^{-c}-\mathrm{e}^{-\epsilon})-c\, C\,.
\]
Since $\phi(x)=w(x)-\epsilon \leq\sup_Xw-\epsilon$, we may choose $c>0$, independently of the point and the test jet, sufficiently small so that the preceding expression is positive. Therefore every upper test jet of $w_\epsilon$ has distance at least $c$ from the complement of $\mathcal F$. Thus $w_\epsilon$ is strictly $\mathcal F$-subharmonic.

The uniform convergence $w_\epsilon\to w$ gives strict approximation, so Theorem \ref{thm:HL} yields comparison. To obtain existence by applying Perron's method of \cite[Theorem 12.4]{HL11}, we only need to show that equation \eqref{eq:mineigen} admits a subsolution and a supersolution. Since $\lambda_{\min,\omega}(\eta)$ is continuous, there are constants $0<a\leq b$ such that $-b\leq \lambda_{\min,\omega}(\eta)\leq -a $. Then the constants $m:=-\log(2b)$ and $M:=-\log(a/2) $ are a strict subsolution and a strict supersolution, respectively.
\end{proof}

\section{Vanishing Monge--Ampère measure}
We now show that a continuous viscosity solution of the smallest-eigenvalue equation has vanishing Monge--Amp\`ere measure. The argument uses local approximation by smooth solutions of Dirichlet problems. Before doing this, we will need the following convergence argument for continuous $(1,1)$-forms.

\begin{lem}\label{Lem:technical}
Let $U\subseteq \C^n$ be an open subset. Let $\chi_i$ be a sequence of continuous real $(1,1)$-forms on $U$ and $u_i\in \PSH(U,\chi_i)\cap L^\infty_{\mathrm{loc}}(U)$. Let $u\in \mathcal{C}^0(U)$ and $\chi$ be a continuous real $(1,1)$-form on $U$ such that $u_i \to u $ and $\chi_i\to\chi$ locally uniformly as $i\to \infty$, then for all $1\leq k\leq n$
\begin{equation}\label{eq:wcont}
(\chi_i+dd^cu_i)^k \to (\chi+dd^cu)^k\,, \qquad \text{as }i\to + \infty\,,
\end{equation}
weakly in the sense of currents. In particular $u\in \PSH(U,\chi)$.
\end{lem}
\begin{proof}
Without loss of generality we can work on a relatively compact unit ball $B$ inside $U$. Since the $\chi_i$'s converge locally uniformly, their coefficients are uniformly bounded on $\bar B$, hence we may choose a smooth strictly psh function $\rho$ such that $dd^c \rho \geq \chi_i$ for all $i$ and it follows that $u_i+\rho\in \PSH(B)$ for all $i$. In particular, since $u_i + \rho \to u+\rho$ locally uniformly, we also have $u+\rho \in\PSH(B)$. Also, local uniform convergence gives convergence in distributions, thus $\chi_i+dd^c u_i \to \chi + dd^c u $ in the sense of currents, implying $u\in \PSH(B,\chi)$. For simplicity, fix $0\leq j \leq k \leq n $, and set
\[
\beta=dd^c\rho\,, \quad 
T_i:=(\beta + dd^cu_i )^j\,,\quad
T:=(\beta + dd^cu)^j\,,\quad
S_i:=(\chi_i-\beta)^{k-j}\,,\quad
S:=(\chi-\beta)^{k-j}\,.
\]
It follows from \cite[Chapter~III, Corollary~3.6]{Dem12} that $T_i \to T$. Clearly also $S_i \to S$ locally uniformly as $i\to + \infty$. We want to show that $T_i\wedge S_i \to T\wedge S$. Fix a smooth test $(n-k,n-k)$-form $\Phi$ supported on a compact $K\Subset B$ we have
\begin{equation}\label{eq:conv}
\left \langle T_i\wedge S_i - T\wedge S,  \Phi \right \rangle= \left \langle T_i ,  (S_i-S)\wedge \Phi \right \rangle+\left \langle T_i-T, S\wedge \Phi \right \rangle\,.
\end{equation}
The first term tends to zero because $S_i \to S$ uniformly on $K$ and
\[
\left |\left \langle T_i ,  (S_i-S) \wedge \Phi \right \rangle\right| \leq C\|S_i-S\|_{L^\infty(K)}\|\Phi\|_{L^\infty(K)}\int_K T_i\wedge\beta^{n-j}\,,
\]
for a uniform constant $C>0$. Note that the Chern--Levine--Nirenberg inequality \cite[Chapter~III, (3.3)]{Dem12} implies that the integral on the right-hand side is uniformly bounded. To handle the second term in \eqref{eq:conv} note that $S\wedge\Phi$ need not be smooth, therefore we take an approximating sequence $\tilde S_\ell $ of smooth $(n-j,n-j)$-forms compactly supported on $K'$ such that $K\Subset \mathrm{int}(K')\Subset B$ and $\tilde S_\ell \to S\wedge \Phi$ uniformly on $K'$ as $\ell \to + \infty$. Then, as before we have
\[
\begin{split}
|\langle T_i-T, S\wedge\Phi \rangle|&\leq |\langle T_i-T, \tilde S_\ell \rangle |+ |\langle T_i,\tilde S_\ell-S\wedge\Phi \rangle|  +|\langle T,\tilde S_\ell-S\wedge\Phi \rangle|\\
& \leq |\langle T_i-T, \tilde S_\ell \rangle |+ C' \|\tilde S_\ell-S\wedge\Phi\|_{L^\infty(K')} \left( \int_{K'} T_i\wedge \beta^{n-j}+\int_{K'} T\wedge \beta^{n-j} \right)\,.
\end{split}
\]
Again the integrals are uniformly bounded by the Chern--Levine--Nirenberg inequalities and $T_i \to T$ means exactly that the first term tends to zero as $i\to +\infty$. Therefore, letting first $i\to + \infty $ and then $\ell \to +\infty$ concludes that
\[
T_i\wedge S_i \to T\wedge S\,, \qquad \text{as }i\to +\infty\,.
\]
Finally, using the expression \eqref{eq:expansion} we deduce \eqref{eq:wcont}.
\end{proof}



\begin{lem}\label{lem:mongeampere}
Let $(X^n,\omega)$ be a compact Hermitian manifold, $n\geq 2$, and $\chi$ a continuous real $(1,1)$-form on $X$. If $u\in \mathcal{C}^0(X)$ is a viscosity solution of the equation
\[
\lambda_{\min,\omega}(\chi +dd^cu)=0\,,
\]
then $u\in \PSH(X,\chi)$ and its Monge--Ampère measure vanishes, namely
\[
(\chi + dd^cu)^n=0\,.
\]
\end{lem}
\begin{proof}
We work locally and approximate $u$ by smooth solutions of nondegenerate Monge--Amp\`ere equations. After translating and rescaling coordinates, we may assume there is a unit ball $B$ centred at the origin with closure contained in a local chart $U$. Denote $\omega_0:= dd^c |z|^2$ the standard K\"ahler form on $B$ and fix a constant $c>0$ such that $\omega \leq c \,\omega_0$. Approximate $\chi$ and $u\vert_{\partial B}$ via smooth sequences $\chi_i, \phi_i$ converging uniformly to $\chi$ and $u\vert_{\partial B}$, respectively. Take also a sequence $\epsilon_i>0 $ decreasing to $0$ as $i\to + \infty$. Applying \cite[Theorem 1.1]{GL10}, we find solutions $w_i\in \mathcal{C}^\infty(\bar B)$ of the Dirichlet problem
\[
\begin{cases}
\chi_i+ dd^cw_i>0\,,\\
(\chi_i+ dd^cw_i)^n=\epsilon_i\omega^n & \text{on }\bar B\,,\\
w_i\vert_{\partial B}=\phi_i & \text{on }\partial B\,.
\end{cases}
\]
Indeed, we only need to check the existence of a subsolution. Choose a smooth extension $\tilde \phi_i$ of $\phi_i$ over $\bar B$, then we claim that
\[
\underline w_i:=\tilde \phi_i+K_i(|z|^2-1)
\]
is a subsolution for a choice of a constant $K_i>0$ large enough. Obviously $\underline w_i\vert_{\partial B}=\tilde \phi_i \vert_{\partial B}=\phi_i$, furthermore
\[
\chi_i+dd^c\underline w_i=\chi_i + dd^c \tilde \phi_i +K_i\omega_0
\]
and we may choose $K_i$ large enough to guarantee $\chi_i+ dd^c\underline w_i> 0$ on $\bar B$ and $(\chi_i+dd^c \underline w_i)^n \geq \epsilon_i \omega^n$, thus proving the claim.

We next prove that these solutions converge uniformly to $u$ by constructing upper and lower barriers. Choose a sequence $\delta_i \to 0$ so that $-\delta_i \omega\leq \chi_i-\chi \leq \delta_i \omega$. Since $\chi_i+dd^c w_i$ is strictly positive and its top-wedge power is $\epsilon_i\omega^n$ we deduce
\[
0<\lambda_{\min,\omega}(\chi_i+dd^c w_i) \leq \epsilon_i^{1/n}
\]
and therefore
\begin{equation}\label{eq:lambdabound}
-\delta_i \leq \lambda_{\min,\omega}(\chi+dd^c w_i) \leq \delta_i+\epsilon_i^{1/n}\,.
\end{equation}
Choose a sequence $t_i>\delta_i+\epsilon_i^{1/n}$ converging to $0$ and denote $b_i:=\|\phi_i-u\|_{\mathcal{C}^0(\partial B)}$. Define the smooth functions
\[
w_i^-:=w_i+c\,t_i(|z|^2-1)-b_i\,, \qquad w_i^+:=w_i-c\,t_i(|z|^2-1)+b_i\,.
\]
Clearly
\begin{equation}\label{eq:boundaryorder}
w_i^-\vert_{\partial B}=\phi_i-b_i\leq u\vert_{\partial B} \leq\phi_i+b_i= w_i^+\vert_{\partial B}\,,
\end{equation}
and from \eqref{eq:lambdabound} and the fact that $\omega \leq c \,\omega_0$ we deduce
\begin{equation}\label{eq:nocontact}
\chi + dd^c w_i^- >0\,, \qquad \lambda_{\min,\omega}(\chi+dd^c w_i^+) <0\,.
\end{equation}
We aim to show that \eqref{eq:nocontact} implies \eqref{eq:boundaryorder} over the whole $B$, not just the boundary. Indeed, assume by contradiction that $\max_{\bar B}(w_i^--u)>0$, then $w_i^--\max_{\bar B}(w_i^--u)$ would be a lower test function but since the first inequality of  \eqref{eq:nocontact} is strict, this contradicts the fact that $u$ is a viscosity solution. Hence $w_i^-\leq u$. Similarly, if $w_i^+-u$ had a negative interior minimum, subtracting such minimum from $w_i^+$ would give an upper test function, and the contradiction would follow from the second inequality in \eqref{eq:nocontact}. Thus we have $w_i^-\leq u \leq w_i^+$ which implies
\[
-c\,t_i-b_i\leq c\,t_i(|z|^2-1)-b_i\leq u-w_i\leq -c\,t_i(|z|^2-1)+b_i \leq c\,t_i+b_i
\]
and therefore
\[
\|u-w_i \|_{\mathcal{C}^0(\bar B)} \leq c\,t_i+b_i \to 0\,, \qquad \text{as }i\to +\infty\,.
\]
Finally, uniform convergence allows us to pass to the limit in the Monge--Amp\`ere measures using Lemma \ref{Lem:technical} to deduce that $u\in PSH(B,\chi)$ and
\[
(\chi_i+dd^c w_i)^n \to (\chi+dd^c u)^n \,, \qquad \text{as }i \to + \infty\,, \qquad \text{on }B\,,
\]
on the other hand
\[
(\chi_i+dd^c w_i)^n=\epsilon_i \omega^n \to 0 \,, \qquad \text{as }i \to + \infty\,, \qquad \text{on }B\,.
\]
With a standard covering argument, we infer $u\in \PSH(X,\chi)$ and $(\chi+dd^cu)^n=0$ on the whole $X$, concluding the proof.
\end{proof}

\section{Proof of Theorem \ref{thm:main}}

\begin{prop}\label{Prop:key}
Let $X^n$ be a compact complex manifold. For every lcK structure $(\omega,\theta)$ there exists $x\in X$ such that $d^c\theta_x \geq 0$.
\end{prop}
\begin{proof}
Suppose by contradiction that $\lambda_{\min,\omega}(d^c\theta) <0$ everywhere on $X$. Then by Lemma \ref{lem:viscosity} there exists a unique continuous viscosity solution of
\[
\lambda_{\min,\omega}(d^c\theta+dd^cv)+\mathrm{e}^{-v}=0\,.
\]
Choosing $\chi=d^c\theta +\mathrm{e}^{-v}\omega$ we can apply Lemma \ref{lem:mongeampere} to deduce that
\[
d^c\theta+dd^cv+\mathrm{e}^{-v}\omega \geq 0\,, \qquad (d^c\theta+dd^cv+\mathrm{e}^{-v}\omega )^n=0\,.
\]
Since $v$ is continuous, we can use the approximation result of B\l ocki--Ko\l odziej \cite[Theorem 2]{BK07} and find smooth functions $v_i $ decreasing to $ v$ and a sequence $\delta_i \searrow 0$ such that
\[
d^c\theta+dd^cv_i+\mathrm{e}^{-v}\omega \geq -\delta_i\omega\,.
\]
Note that Dini's Theorem guarantees that the convergence $v_i\to v$ is uniform. Let $\epsilon_i=\|v_i-v\|_\infty$ and set $ c_i=\mathrm{e}^{\epsilon_i}(1+\delta_i\mathrm{e}^{\sup_Xv}) $. Then $c_i\to1$ and $c_i\mathrm{e}^{-v_i}\geq \mathrm{e}^{-v}+\delta_i$ everywhere.  Hence
\begin{equation}\label{eq:BK}
d^c\theta+dd^cv_i+c_i\mathrm{e}^{-v_i}\omega\geq0\,.
\end{equation}
The smooth form $\mathrm{e}^{-v_i}\omega$ is lcK, and its Lee curvature is $d^c\theta_i=d^c\theta+dd^cv_i$.  Thus we have
$d^c\theta_i+c_i\mathrm{e}^{-v_i}\omega=d^c\theta+dd^cv_i+c_i\mathrm{e}^{-v_i}\omega\geq 0$ and by \eqref{volume} applied to $\mathrm{e}^{-v_i}\omega$ we infer
\begin{equation}\label{eq:lower}
\liminf_{i\to \infty}\int_X (d^c\theta+dd^cv_i+c_i\mathrm{e}^{-v_i}\omega)^n \geq \liminf_{i\to \infty}c_i^n\int_X\mathrm{e}^{-nv_i}\omega^n=\int_X \mathrm{e}^{-nv}\omega^n >0\,.
\end{equation}
On the other hand, since $d^c\theta+ \mathrm{e}^{-v}\omega$ is bounded, there is a uniform lower bound for $dd^cv_i$, by \eqref{eq:BK}. We also have $d^c\theta +c_i\mathrm{e}^{-v_i}\omega \to d^c \theta + \mathrm{e}^{-v}\omega$ uniformly. Therefore, taking a finite cover of local charts and a subordinated partition of unity, by applying Lemma \ref{Lem:technical} in every such chart we deduce
\[
\lim_{i\to \infty} \int_X (d^c\theta+dd^cv_i+c_i\mathrm{e}^{-v_i}\omega)^n = \int_X(d^c\theta+dd^cv+\mathrm{e}^{-v}\omega )^n=0\,,
\]
which contradicts \eqref{eq:lower}.
\end{proof}

We are ready to present the proof of Theorem \ref{thm:main}.

\begin{thm}
Let $(X^n,\omega,\theta)$ be a compact strict lcK manifold, $n\geq 2$. Then, for every Gauduchon metric $\omega_{\mathrm{G}}$ we have
\begin{equation}\label{eq:Gaupos}
\int_X d^c\theta \wedge \omega_{\mathrm{G}}^{n-1}> 0\,.
\end{equation}
In particular $[d^c\theta]_{\mathrm{BC}}$ is pseudoeffective and $X$ admits no compatible balanced metric.
\end{thm}
\begin{proof}
Suppose first that $\int_Xd^c\theta \wedge \omega_{\mathrm{G}}^{n-1} < 0 $. Write
\[
C(\theta):=n\frac{\int_X d^c\theta \wedge \omega_{\mathrm{G}}^{n-1}}{\int_X \omega_{\mathrm{G}}^n} < 0\,.
\]
Then, since
\[
\int_X\left(  \Lambda_{\mathrm{G}}d^c\theta-C(\theta)\right)\omega_{\mathrm{G}}^n=0
\]
the Gauduchon condition guarantees that there exists a function $f\in \mathcal{C}^\infty(X)$ such that
\begin{equation}\label{eq:Laplacian}
\Delta_{\mathrm{G}}f=\Lambda_{\mathrm{G}}d^c\theta-C(\theta)\,,
\end{equation}
where $ \Delta_{\mathrm{G}}f:= \Lambda_{\omega_\mathrm{G}}dd^cf$ denotes the Chern-Laplacian of $\omega_{\mathrm{G}}$. The conformal metric $\mathrm{e}^f\omega$ is still lcK and its Lee curvature is $d^c\theta -dd^c f$ and its trace with respect to $\omega_{\mathrm{G}}$ is negative thanks to \eqref{eq:Laplacian}. In particular $\lambda_{\min,\omega_{\mathrm{G}}}(d^c\theta -dd^c f)<0$. However, by Proposition \ref{Prop:key} this is not possible. Therefore
\begin{equation}\label{eq:semiposGau}
\int_X d^c \theta \wedge \omega_{\mathrm{G}}^{n-1} \geq 0\,, \qquad \text{for every Gauduchon metric $\omega_{\mathrm{G}}$.}
\end{equation}

Next, we show that such an inequality is strict. By Stokes' Theorem the pairing is unaffected by conformal changes of $\omega$. Hence, up to a conformal change, we may assume that $\omega$ is Gauduchon thanks to \cite{Gau77b}. Integrating by parts gives
\[
\int_Xd^c\theta \wedge \omega^{n-1} =(n-1)\int_X \theta \wedge J\theta  \wedge \omega^{n-1}\,,
\]
which cannot vanish because we assumed $\omega$ to be strict lcK. Hence \eqref{eq:Gaupos} holds for $\omega$. Suppose by contradiction that there is a Gauduchon metric $\hat \omega_{\mathrm{G}}$ for which
\begin{equation}\label{eq:vanishing}
\int_X d^c \theta \wedge \hat \omega_{\mathrm{G}}^{n-1}=0\,.
\end{equation}
Then, for $\epsilon >0$ small enough the difference $\hat \omega_{\mathrm{G}}^{n-1}-\epsilon \omega^{n-1}$ is a positive $dd^c$-closed $(n-1,n-1)$-form. Hence it is the $(n-1)$-power of a unique Gauduchon metric $\tilde \omega_{\mathrm{G}}$ by \cite[pp. 279--280]{Mic82}. By \eqref{eq:semiposGau} and \eqref{eq:vanishing}, such a metric satisfies
\[
0\leq \int_X d^c \theta \wedge \tilde \omega_{\mathrm{G}}^{n-1}=\int_X d^c \theta \wedge (\hat \omega_{\mathrm{G}}^{n-1}-\epsilon \omega^{n-1} )=-\epsilon \int_X d^c \theta \wedge \omega^{n-1}<0\,,
\]
reaching a contradiction. Therefore \eqref{eq:Gaupos} holds for every Gauduchon metric $\omega_{\mathrm{G}}$.

Note that the same contradiction is obtained if we replace $\hat \omega_{\mathrm{G}}$ with any balanced metric because by integration by parts \eqref{eq:vanishing} is satisfied under this assumption. Hence, $X$ does not admit any compatible balanced metric.

Finally, the assertion about pseudoeffectivity of $[d^c\theta]_{\mathrm{BC}}$ follows from the Lamari criterion \cite[Lemme 3.3]{Lam99} (see also \cite[Theorem 2.18]{OV25b}) and the observation that by Stokes' theorem the pairing in \eqref{eq:Gaupos} only depends on the Bott--Chern cohomology class $[d^c\theta]_{\mathrm{BC}}$ and the Aeppli class $[\omega_{\mathrm{G}}^{n-1}]_{\mathrm{AE}}$. Pseudoeffectivity and the criterion \cite[Proposition 4.3]{Pop13} now imply that $X$ admits no compatible strongly Gauduchon metrics.
\end{proof}

\section{lcK and SKT metrics}

In this section we study the incompatibility problem between lcK and SKT metrics. We begin investigating the case of compact quotients of Lie groups. For this case, it will be useful to observe that the Lee curvature of a left-invariant Lee form is semipositive. 




\begin{cor}\label{thm:balanced}
Let $M=\Gamma\backslash G$ be a compact quotient of a Lie group by a lattice of complex dimension $n\geq2$, endowed with a left-invariant complex structure $J$. Suppose that $(M,J)$ admits a strict lcK metric, whose Lee class belongs to the image of
$$
H^1(\mathfrak g)\longrightarrow H^1_{\mathrm{dR}}(M)\,.
$$
Then there exists a left-invariant representative $\theta$ of the Lee class such that $d^c\theta$ is semipositive.
\end{cor}
\begin{proof}
By \cite{Bel00} the assumption that the Lee class belongs to the image of $
H^1(\mathfrak g)\longrightarrow H^1_{\mathrm{dR}}(M) $ implies the existence of a left-invariant representative $\theta$. Then $d^c\theta$ is semipositive at some point by Proposition \ref{Prop:key} and by left-invariance it must be semipositive everywhere.
\end{proof}

As a matter of fact, the following more general fact holds:

\begin{prop}
Let $\g$ be a unimodular Lie algebra equipped with an lcK structure $(\omega,\theta)$ then $d^c \theta$ is semipositive.
\end{prop}
\begin{proof}
Since $d^c\theta$ is a $(1,1)$ form, we can take a basis of $\mathfrak{g}$ with respect to which the matrix of $\omega$ is the identity and that of $d^c\theta$ is diagonal. The strategy is very close to that of Lemma \ref{eq:mineigen}. Suppose, by contradiction, that $d^c\theta$ has a negative eigenvalue. Let $ -\lambda $ be the most negative eigenvalue of $d^c\theta$. Define
$$
\alpha:=d^c\theta+\lambda\omega.
$$
Then $\alpha\geq0$, and $\alpha$ has a zero eigenvalue. Let $ k $ be the rank of $ \alpha $, i.e. $\alpha^k\neq 0$ but $\alpha^{k+1}=0$.

Note that we may assume $k>0$, otherwise we would have $ 0=d\alpha=\lambda\theta\wedge\omega,$ which, since $n\geq2$, implies $\theta=0$, yielding a contradiction. By unimodularity, all $(2n-1)$-forms are closed. Hence 
\[
\begin{split}
0 &= d\left(J\theta\wedge\alpha^k\wedge\omega^{n-k-1}\right)\\
&=(\lambda\omega-\alpha)\wedge \alpha^k\wedge\omega^{n-k-1}- k\lambda J\theta \wedge \theta\wedge\alpha^{k-1}\wedge\omega^{n-k}-
(n-k-1) J\theta \wedge\alpha^k\wedge\theta \wedge \omega^{n-k-1}\\
&=\lambda\alpha^k\wedge\omega^{n-k}+ k\lambda \theta \wedge J\theta\wedge\alpha^{k-1}\wedge\omega^{n-k}+
(n-k-1) \theta \wedge J\theta\wedge\alpha^k\wedge\omega^{n-k-1}>0.
\end{split}
\]
This gives the desired contradiction, hence
$ d^c\theta\geq0.$
\end{proof}

\begin{thm}
Let $M=\Gamma\backslash G$ be a compact quotient of a Lie group by a lattice of complex dimension $n\geq3$, endowed with a left-invariant complex structure $J$. Suppose that $(M,J)$ admits a strict lcK metric, whose Lee class belongs to the image of
$$
H^1(\mathfrak g)\longrightarrow H^1_{\mathrm{dR}}(M).
$$
Then $(M,J)$ admits no SKT metric.
\end{thm}
\begin{proof}
By assumption $(M,J)$ admits a left-invariant strict lcK structure $(\omega,\theta)$ whose Lee form represents the same Lee class. By Theorem \ref{thm:balanced}, $d^c\theta$ is nonzero and semipositive. Let $k$ be its rank, i.e. $(d^c\theta)^k\neq 0$ but $(d^c\theta)^{k+1}=0$.

We claim that 
$$
\Psi:=(d^c\theta)^k\wedge\omega^{n-k-1}.
$$
is a nonzero semipositive $dd^c$-exact
$(n-1,n-1)$-form. Assuming the claim, we may conclude as follows. Let $\Phi$ be a $(n-2,n-2)$ form such that $\Psi=dd^c \Phi$ and assume by contradiction that $(M,J)$ admits an SKT metric $\omega_{\mathrm{SKT}}$. Then, by integration by parts
\[
0<\int_M \Psi \wedge \omega_{\mathrm{SKT}}=\int_M dd^c\Phi\wedge \omega_{\mathrm{SKT}}=\int_M \Phi \wedge dd^c \omega_{\mathrm{SKT}}=0
\]
which is impossible.

Now we prove the claim. By Theorem \ref{thm:balanced} the form $\Psi$ is clearly semipositive and nonzero. Therefore we only need to prove that $\Psi$ is $dd^c$-exact. Thanks to unimodularity, for all $1\leq p \leq n$ we have
\[
0 = d(
J\theta\wedge (d^c\theta)^{p-1}\wedge\omega^{n-p} )= -(d^c\theta)^p\wedge\omega^{n-p}
+ (n-p) \theta\wedge J\theta
\wedge(d^c\theta)^{p-1}\wedge\omega^{n-p}.
\]
i.e.
\begin{equation}\label{eq:key}
  (d^c\theta)^p\wedge\omega^{n-p}=  (n-p) \theta\wedge J\theta
\wedge(d^c\theta)^{p-1}\wedge\omega^{n-p}\,.
\end{equation}

In particular \eqref{eq:key} shows that $1\leq k \leq n-1$. If $k=n-1$ we conclude from
\[
\Psi=(d^c\theta)^{n-1}=d(-J\theta \wedge (d^c\theta)^{n-2})=-dd^c(\theta \wedge J\theta \wedge (d^c\theta)^{n-3})
\]
and the fact that we assumed $n\geq 3$.

So from now on we may assume $k<n-1$. Using \eqref{eq:key} with $p=k+1$, and the fact that $(d^c\theta)^{k+1}=0$, we obtain
\begin{equation}\label{eq:complement}
0 = (n-k-1) \theta \wedge J\theta\wedge(d^c\theta)^k\wedge\omega^{n-k-1}.
\end{equation}
We can decompose the Lie algebra into $\mathfrak{k}:=\ker(d^c\theta), $ and its orthogonal complement $\mathfrak{k}^\perp$. Both these summands are $J$-invariant. Split accordingly $\theta=\theta_\mathfrak{k}+\theta_{\mathfrak{k}^\perp}$ and $\omega=\omega_\mathfrak{k}+\omega_{\mathfrak{k}^\perp}$. Since $(d^c\theta)^k$ already has maximal degree in $\mathfrak{k}^\perp$, the identity \eqref{eq:complement} implies
\[
\theta_\mathfrak{k}\wedge J\theta_\mathfrak{k}\wedge \omega_\mathfrak{k}^{n-k-1}=0
\]
hence, $\theta_\mathfrak{k}=0$. Thus $\theta$, $J\theta$, and $\theta \wedge J\theta$ are entirely supported on $\mathfrak{k}^\perp$. It follows that both $(d^c\theta)^k $ and $\theta \wedge J\theta\wedge(d^c\theta)^{k-1}$ are top degree forms on $\mathfrak{k}^\perp$. In particular, if we apply \eqref{eq:key} with $p=k$ we deduce
$$
(d^c\theta)^k\wedge\omega^{n-k}_\mathfrak{k}
=(n-k)\theta \wedge J\theta\wedge(d^c\theta)^{k-1}\wedge\omega^{n-k}_\mathfrak{k}
$$
and thus
\begin{equation}\label{eq:rank-identity}
(d^c\theta)^k= (n-k)\theta \wedge J\theta\wedge(d^c\theta)^{k-1}
\end{equation}
because the factor $\omega^{n-k}_\mathfrak{k}$ is a top-degree form on $\mathfrak{k}$. We can now use \eqref{eq:rank-identity}, to get
\[
\Psi=(d^c\theta)^k\wedge\omega^{n-k-1}=(n-k)\theta \wedge J\theta\wedge(d^c\theta)^{k-1}\wedge\omega^{n-k-1}.
\]
On the other hand, 
\[
\begin{split}
dd^c\omega^{n-k-1}= (n-k-1)\left(dJ\theta+(n-k-1)\theta \wedge J\theta\right)\wedge\omega^{n-k-1}.
\end{split}
\]
and thus
\[
\begin{split}
dd^c( (d^c\theta)^{k-1}\wedge\omega^{n-k-1})&= (n-k-1) \left( -(d^c\theta)^k + (n-k-1)\theta \wedge J\theta\wedge(d^c\theta)^{k-1} \right) \wedge\omega^{n-k-1}\\
&=-(n-k-1) \theta \wedge J\theta\wedge(d^c\theta)^{k-1} \wedge\omega^{n-k-1}.
\end{split}
\]
where we used again \eqref{eq:rank-identity}. Consequently,
$$
\Psi=-\frac{n-k}{n-k-1}dd^c( (d^c\theta)^{k-1}\wedge\omega^{n-k-1}),
$$
as claimed.
\end{proof}

While we do not have a proof in general that compact lcK manifolds cannot admit SKT metrics in $\rm{dim}_{\mathbb{C}} \geq 3$, we can give more evidence for their incompatibility by proving the following two results that show two well-known classes of lcK manifolds, together with any bimeromorphic model, cannot bear SKT metrics, namely \textit{Kato manifolds} and \textit{lcK manifolds with potential}. 

We briefly recall for the sake of completeness the basic constructions. A Kato manifold is constructed out of two pieces of data: a modification of the standard ball in $\C$ above the origin, $\pi: \hat{\mathbb{B}} \rightarrow \mathbb{B}$ and a holomorphic embedding $\sigma: \mathbb{B} \rightarrow \hat{\mathbb{B}}$. Take $W:=\hat{\mathbb{B}}\setminus \sigma(\mathbb{B})$ and define $X(\pi, \sigma):=\overline{W}/\sim$, where we denote by $\sim$ the gluing of $\partial{\hat{\mathbb{B}}}$ with $\partial(\sigma(\mathbb{B}))$. The boundary along the gluing is a \textit{global spherical shell} in the sense of Kato (see \cite{Kat77}).

\begin{thm}
A Kato manifold $X(\pi, \sigma)$ of $\rm{dim}_{\mathbb{C}} \geq 3$ cannot admit SKT metrics. 
\end{thm}

\begin{proof} Suppose that $X$ carries a positive real $(1,1)$-form $\omega$ satisfying $\partial\overline{\partial}\omega=0$. Let $S$ be a sphere in the global spherical shell. The manifold $V_0:=X\setminus S$ is identified with $\hat{\mathbb{B}} \setminus\sigma(\overline{\mathbb{B}})$ and embeds holomorphically into
the compactification $\widehat{\mathbb{CP}^{n}}$ of $\hat{\mathbb{B}}$.
(see Section 5 in \cite{Per26b}). Since $\widehat{\mathbb{CP}^{n}}$ is Moishezon, it satisfies the
$\partial\overline{\partial}$-lemma. Let $U$ be a neighbourhood of $S$ biholomorphic to an annulus. Then \cite[Lemma 7.4]{Per26b} gives $H_A^{1,1}(U)=0$. Since $\omega$ is real, this allows us to write
\begin{equation*}
  \omega|_U=\partial u+\overline{\partial} \overline{u},
  \qquad u \in \Omega^{0,1}(U).
\end{equation*}
Choose a compactly supported function $\chi$ on $U$ such that it is equal to $1$ near $S$ and extend $\chi u$
by 0 to $X$. Let us define $\omega_0=\omega-\partial(\chi u)-\overline{\partial}(\chi \bar u)$.
Then $\partial\overline{\partial}\omega_0=0$ and $\omega_0$ vanishes near $S$.
Consequently, $\omega_0|_{V_0}$ extends by 0 to a smooth
$\partial\overline{\partial}$-closed form $\widetilde\omega_0$ on $\widehat{\mathbb{CP}^{n}}$. Moreover, $[\partial\omega_0]_{\overline{\partial}}=[\partial\omega]_{\overline{\partial}}$. The
$\partial\overline{\partial}$-lemma applied on $\widehat{\mathbb{CP}^{n}}$ gives that $\partial\widetilde\omega_0$ is $\overline{\partial}$-exact, so $[\partial\omega]_{\overline{\partial}}$ restricts to 0 on $V_0$. We will show now that the natural restriction
\begin{equation*}
  H_{\overline{\partial}}^{2,1}(X)\xrightarrow{r}H_{\overline{\partial}}^{2,1}(V_0)
\end{equation*}
is injective. Indeed, since $H_{\overline{\partial}}^{2,1}(X) \simeq H^1(X, \Omega^2)$ and $H_{\overline{\partial}}^{2,1}(V_0) \simeq H^1(V_0, \Omega^2)$, we have by the Mayer-Vietoris sequence in \cite[(5) and Theorem 3.4]{Per26b} that the restriction map $r$ is injective. Therefore, $[\partial\omega]_{\overline{\partial}}=0$ on $X$, and there exists $\beta\in\Omega^{2,0}(X)$ such that $\partial\omega=\overline{\partial}\beta$. Since
$\overline{\partial}\partial\beta=-\partial\overline{\partial}\beta=0$, the form $\partial\beta$
is a $(3, 0)$-holomorphic form. However, by \cite[Theorem 3.5]{Per26b}, $H^{3, 0}_{\overline{\partial}}(X)=0$, hence $\partial \beta=0$ and therefore, $\Omega=\omega-\beta-\overline{\beta}$ is a real closed 2-form whose $(1, 1)$-part $\omega$ is positive, namely a Hermitian symplectic form. But this cannot exist by \cite[Theorem 10.6]{IOPR22}.
\end{proof}

We focus now on lcK manifolds with potential. An lcK metric $\omega$ is called with potential if $\omega=d_{\theta}Jd_{\theta}f$ for a smooth function $f$, where $\theta$ is the Lee form of $\omega$ and $d_{\theta}:=d-\theta \wedge \cdot$. They arise as deformations of Vaisman metrics and the prototype example of manifolds carrying lcK metrics with potential, but no Vaisman metrics, are Hopf manifolds associated to a contraction on $\C^{n} \setminus \{0\}$ that is non-diagonal (for more details see \cite{IO25}). We prove the following incompatibility result. 

\begin{thm}\label{potential} Let $(X^n, \omega, \theta)$ be a compact lcK manifold with potential. Then $X$ cannot carry SKT metrics if $n \geq 3$. 
\end{thm}

\begin{proof}
    Like in the Kato case, we aim at proving that the existence of an SKT metric implies the existence of a Hermitian symplectic form. To this aim, we shall make use of the fact that any compact manifold $X$ that is lcK with potential is infinitesimally close to a Vaisman manifold. Indeed, by \cite{OV10b}, there is a holomorphic family $\pi: \mathcal{X} \rightarrow \mathbb{C}$, such that $\mathcal{X}_0:=\pi^{-1}(0)$ is Vaisman and the generic fiber $\mathcal{X}_t:=\pi^{-1}(t)$ for $t \in \mathbb{C}^{*}$ is isomorphic to $X$. This deformation will allow the transfer of some cohomological properties of Vaisman manifolds to lcK with potential. Using the description of Dolbeault and Bott--Chern cohomology given in \cite[Theorem 3.1, Corollary 3.2 and Theorem 4.1]{IO23} and the duality between Aeppli and Bott--Chern cohomology given by $H^{k, l}_{A}(X) \simeq H^{n-k, n-l}_{BC}$, we obtain the following equality that holds for any Vaisman manifold $Y$:
    \begin{equation}\label{cohomequality}
        b_2(Y)={\rm{dim}}_{\mathbb{R}}H^{1, 1}_{A}(Y, \mathbb{R})+2{\rm{dim}}_{\mathbb{C}} H^{2, 0}_{\overline{\partial}}(Y, \mathbb{C}).
    \end{equation}
On one hand, since the Betti numbers are constant in the analytic family, $b_2(\mathcal{X}_t)=b_2(\mathcal{X}_0)$, for all $t \in \mathbb{C}$. On the other hand, by the upper semi-continuity of the Bott--Chern and Hodge numbers, ${\rm{dim}}_{\mathbb{R}}H^{p, q}_{A}(\mathcal{X}_t, \mathbb{R}) \leq {\rm{dim}}_{\mathbb{R}}H^{p, q}_{A}(\mathcal{X}_0, \mathbb{R})$  and $h^{p, q}_{\overline{\partial}}(\mathcal{X}_t) \leq h^{p, q}_{\overline{\partial}}(\mathcal{X}_0)$. However, for any compact complex manifold $X$, the following inequality holds:
\begin{equation}\label{Ker}
    b_2(Y) \leq {\rm{dim}}_{\mathbb{R}}H^{1, 1}_{A}(Y, \mathbb{R})+2{\rm{dim}}_{\mathbb{C}} H^{2, 0}_{\overline{\partial}}(Y, \mathbb{C}).
\end{equation}
Indeed, consider the natural linear map
\begin{equation*}
    P:H_{\mathrm{dR}}^2(Y,\mathbb{R})\longrightarrow H_A^{1,1}(Y,\mathbb{R}),
 \qquad [\alpha]\longmapsto[\alpha^{1,1}]_A.
\end{equation*}
Every class in $\mathrm{Ker}\, P$ has a representative
$\beta+\overline\beta$, where $\beta$ is a closed holomorphic two-form, which gives $\mathrm{dim}_{\mathbb{R}}\mathrm{Ker}\, P\leq 2h_{\overline{\partial}}^{2,0}(Y)$ and therefore \eqref{Ker} holds. Consequently, since for Vaisman manifolds \eqref{Ker} is an equality and by the behaviour of de Rham, Aeppli and Dolbeault cohomology for the analytic family $\mathcal{X}$, we get that \eqref{Ker} is an equality for any manifold that is lcK with potential, hence $P$ is surjective. This further implies that if $X$ admits an SKT metric $\omega$, there exists a closed real two-form $\alpha$ such that $[\omega]_A=[\alpha^{1, 1}]_A$, so there is $u \in \Omega^{1, 0}(X)$ such that $\omega-\alpha^{1, 1}=\overline{\partial} u+ \partial \overline{u}$ and the real two-form $\Omega:=\alpha+d(u+\overline{u})$ is closed and its $(1, 1)$-part is precisely $\omega$, hence it is a Hermitian symplectic form. However, by \cite{YZZ23} the existence of a Hermitian symplectic form $\Omega$ implies there exists a strongly Gauduchon metric on $X$, which is impossible by Theorem \ref{thm:main}.
\end{proof}

Finally, we prove the incompatibility is inherited by any bimeromorphic model. 

\begin{thm} A compact complex manifold $X$ that is bimermorphic to a Kato or an lcK with potential one cannot admit SKT metrics if $\mathrm{dim}_{\C}X \geq 3$. 
\end{thm}

\begin{proof} The crucial step is to prove that the cohomological relation provided by \eqref{cohomequality} is a bimeromorphic invariant. Indeed, by the Weak factorization lemma \cite[Theorem 0.3.1]{AKMW02}, a bimeromorphism factors into blow-ups and blow-downs along smooth centers. However, $h^{2, 0}_{\overline{\partial}}$ is a bimeromorphic invariant (see \cite[Corollary 1.4]{RYY19}) and if $\tilde{Y} \rightarrow Y$ is a blow-up along $Z$, then $\mathrm{dim}_{\mathbb{R}}H^{1, 1}_A (\tilde{Y})=\mathrm{dim}_{\mathbb{R}}H^{1, 1}_A (Y)+b_0(Z)$ (see \cite{AB95}) and $b_2(\tilde{Y})=b_2(Y)+b_0(Z)$ (see for instance \cite[Theorem 7.31]{Voi02}, where the proof is given for K\"ahler manifolds but the proof works without such assumption). Therefore, \eqref{cohomequality} is unchanged for any blow-ups and blow-down, hence a bimeromorphic invariant. 

In the proof of Theorem \ref{potential}, we argue that lcK with potential manifolds satisfy \eqref{cohomequality}. As a matter of fact, the same holds for Kato manifolds \cite[Theorem 3.5]{Per26b} and therefore, for any bimeromoprhic model of this kind of manifolds. The same argument as in the proof of Theorem \ref{potential} reveals that using \eqref{cohomequality}, the existence of an SKT metric implies the existence of a Hermitian symplectic form $\Omega=\alpha+\tilde{\omega}+\overline{\alpha}$, where $\alpha \in \Omega^{2,0}$. As a matter of fact, by \cite{YZZ23}, we get that the existence of a Hermitian symplectic form $\Omega$ gives a strongly Gauduchon metric. By the invariance of existence of strongly Gauduchon metrics on modifications in \cite{Pop13a} and the Weak factorization lemma, this would imply their existence on lcK with potential or Kato manifolds, which is impossible. 
\end{proof}

\noindent{\bf{AI declaration and acknowledgements:}} The authors acknowledge the use of Chat GPT 6 Astra in the proof of Theorem 1.1, which was developed through prompting and exploration of strategies. This was completed in September 2026. The contribution of Astra was the viscosity solution idea and a first draft of its proof. The manuscript was entirely written by the authors after checking all the mathematical content, for which we take full responsibility. Both authors are part of the DFF Sapere Aude grant ``Conformal geometry: metrics and cohomology'', carried out at Aarhus University.

\bibliographystyle{siam}
\addcontentsline{toc}{section}{Bibliography}
\bibliography{references}

\end{document}